\documentclass[12pt, a4paper]{amsart}
\usepackage{amsmath}
\usepackage{amsthm,graphics,tabularx,amssymb,shapepar}
\usepackage{mathtools}
\usepackage{stmaryrd}
\usepackage{fullpage}
\usepackage{enumerate,enumitem}
\usepackage{caption}
\usepackage{tikz-cd}
\usepackage{amscd}
\usepackage[cmyk]{xcolor}
\usepackage{comment}
\excludecomment{review}

\usepackage{hyperref}
\usepackage[
backend=biber,
style=alphabetic,
sorting=nyt,
maxnames=9,
minnames=1,
maxalphanames=99,
]{biblatex}
\makeatletter
\newcommand*{\rom}[1]{\expandafter\@slowromancap\romannumeral #1@}
\makeatother

\newcommand{\BC}{{\mathbb {C}}}

\newcommand{\BR}{{\mathbb {R}}}

\newcommand{\BZ}{{\mathbb {Z}}}

\newcommand{\CO}{{\mathcal {O}}}

\newcommand{\CS}{{\mathcal {S}}}
\newcommand{\CT}{{\mathcal {T}}}

\newcommand{\GL}{{\mathrm{GL}}}

\newcommand{\GSp}{{\mathrm{GSp}}}

\newcommand{\Hom}{{\mathrm{Hom}}}

\newcommand{\Ind}{{\mathrm{Ind}}}
\newcommand{\ind}{{\mathrm{ind}}}

\renewcommand{\Re}{{\mathrm{Re}}}

\newcommand{\SL}{{\mathrm{SL}}}

\newcommand{\Tr}{\operatorname{Tr}}

\newcommand{\Ext}{\operatorname{Ext}}

\newcommand{\diag}{\operatorname{diag}}

\newcommand{\sgn}{\operatorname{sgn}}

\newcommand{\oH}{\operatorname{H}}

\newcommand{\g}{\mathfrak g}

\renewcommand{\k}{\mathfrak k}

\renewcommand{\b}{\mathfrak b}

\newcommand{\n}{\mathfrak n}

\renewcommand{\v}{\mathfrak v}

\newcommand{\abs}[1]{\lvert#1\rvert}

\newcommand{\be}{\begin {equation}}
\newcommand{\ee}{\end {equation}}
\newcommand{\bee}{\begin {equation*}}
\newcommand{\eee}{\end {equation*}}

\newcommand{\fre}{{Fr\'{e}chet }}
\newcommand{\kun}{{K\"{u}nneth }}

\newcommand{\smod}{\CS\mathrm{mod}}

\newcommand{\ta}{\prescript{t}{}{a}}

\newtheorem{thm}{Theorem}[section]
\newtheorem{cort}[thm]{Corollary}
\newtheorem{lemt}[thm]{Lemma}
\newtheorem{prpt}[thm]{Proposition}

\theoremstyle{remark}

\theoremstyle{remark}
\newtheorem*{rremark}{Remark}

\DeclareMathOperator{\Irr}{Irr}

\begin{document}
\title{Generalized linear periods and theta correspondence}
\author[Z. Geng]{Zhibin Geng}
\address{Department of Mathematics and New Cornerstone Science Laboratory, The University of Hong Kong}
\email{gengzb@hku.hk}
\date{\today}

\begin{abstract}
Let $F$ be a local field of characteristic zero. We prove that for every irreducible generic representation of $\GL_{a+b}(F)$, the space of generalized linear periods with respect to any character of $\GL_a(F)\times\GL_b(F)$ is at most one-dimensional and vanishes if $|a-b|\geq2$.
When $b=a+1$, we also characterize the existence of these periods in terms of the $L$-parameter, assuming in the non-archimedean case that the ratio of the two characters is a square.
As a main ingredient of the proof, we show that the full theta lift of an irreducible generic representation of $\GL_{n+1}(F)$ to $\GL_n(F)$ is irreducible whenever it is nonzero.
\end{abstract}

\maketitle

\tableofcontents

\section{Introduction}\label{Sec: intro}

Let $F$ be a local field of characteristic zero. For a positive integer $n$, let $G_n:=\GL_n(F)$.
Here and henceforth, by an irreducible representation of $G_n$, we mean an irreducible Casselman--Wallach representation when $F$ is archimedean and an irreducible smooth representation when $F$ is non-archimedean.
For positive integers $a$ and $b$, let
\[
 H_{a,b}:=\left\{\begin{bmatrix}g_1&\\ &g_2\end{bmatrix}
 \ \bigg|\ g_1\in G_a,\ g_2\in G_b\right\}\subset G_{a+b}.
\]
For an irreducible representation $\pi$ of $G_{a+b}$ and a character $\chi$ of $H_{a,b}$, we call a nonzero element of
\[
 \Hom_{H_{a,b}}(\pi,\chi)
\]
a \emph{generalized linear period} of $\pi$ with respect to $\chi$. When $a=b$, it is usually called a \emph{twisted linear period}.

A natural question is whether the above space is at most one-dimensional.
When $a=b$, Chen--Sun \cite{chen2020uniqueness} proved the multiplicity one property for good characters of $H_{a,a}$. Their result was extended to the case $b=a+1$ by Lu \cite{Lu2022GLP}.
In this paper, we study generalized linear periods of generic representations and allow arbitrary characters of $H_{a,b}$. Our first result is the following.

\begin{thm}[Theorem~\ref{Thm: uniqueness}]\label{Thm: main generic periods}
Let $\pi$ be an irreducible generic representation of $G_{a+b}$ and let $\chi$ be a character of $H_{a,b}$. Then
\[
 \dim\Hom_{H_{a,b}}(\pi,\chi)\leq1.
\]
Moreover, if $|a-b|\geq2$, then
\[
 \Hom_{H_{a,b}}(\pi,\chi)=0.
\]
\end{thm}

When $F$ is non-archimedean, the cases $a=b$ and $|a-b|\geq2$ were proved by Lu \cite[Corollary~3.3 and Theorem~3.7]{Lu26Shalika}. For the archimedean case with $a=b$, see \cite[Corollary~1.5]{geng2025Shalika}.
We give a uniform proof of Theorem~\ref{Thm: main generic periods} over all local fields of characteristic zero using the theta correspondence.

In two recent preprints \cite{li2026archimedean,li2026nonarchi},
the multiplicity one assertion of this theorem was established
for arbitrary irreducible representations, where the authors use a different approach based on the Gelfand--Kazhdan criterion.

We are also interested in the distinction problem, namely, when the space $\Hom_{H_{a,b}}(\pi,\chi)$ is nonzero. In view of Theorem~\ref{Thm: main generic periods}, up to interchanging the two blocks, it suffices to consider the cases $b=a$ and $b=a+1$.
The case for $a=b$ has been studied in \cite{matringe2017shalika,anandavardhanan2024sign,geng2025Shalika}.
In the following, we consider the case $b=a+1$.

Let $\chi$ be a character of $F^\times$. We also write $\chi$ for the character $\chi\circ\det$ of a general linear group. Denote by $\BC$ the trivial representation.
In the framework of relative Langlands duality \cite{BZSV2024Relative}, the distinction problem for $H_{n,n+1}$ with respect to $\chi\boxtimes\BC$ is related to the quadruple
\[
 (\GL_{2n+1}\times\GL_1,\GL_n\times\GL_{n+1},0,\iota),
\]
where
\[
 \begin{array}{rcl}
 \iota:(\GL_n\times\GL_{n+1})\times\SL_2&\longrightarrow&\GL_{2n+1}\times\GL_1,\\
 ((A,B),s)&\longmapsto&(\diag(A,B),(\det A)^{-1}).
 \end{array}
\]
The expected dual quadruple is
\[
 (\GL_{2n+1}\times\GL_1,\GSp_{2n},0,\check\iota),
\]
where
\[
 \begin{array}{rcl}
 \check\iota:\GSp_{2n}\times\SL_2&\longrightarrow&\GL_{2n+1}\times\GL_1,\\
 (g,s)&\longmapsto&(\diag(1,g),\lambda(g)).
 \end{array}
\]
Here $\lambda:\GSp_{2n}\to\GL_1$ is the similitude character. When $\chi$ is trivial, this duality has been considered in \cite[Table~1.5.1]{BZSV2024Relative} and \cite{LX2025Relative}.

Denote by $\phi_\pi$ the $L$-parameter of $\pi$ under the local Langlands correspondence, which will be recalled in Subsection~\ref{Subsec: LLC}. We view $\chi$ as a one-dimensional $L$-parameter by local class field theory.
A $2n$-dimensional $L$-parameter $\phi_0$ is of $\chi$-symplectic type if, up to conjugacy, it takes values in $\GSp_{2n}(\BC)$ with similitude character $\chi$.
In the following theorem, we establish the distinction criterion predicted by the above dual quadruple for generic representations.

\begin{thm}[Theorem~\ref{Thm: existence}]\label{Thm: main generic period existence}
Let $\pi$ be an irreducible generic representation of $G_{2n+1}$ and let $\chi$ be a character of $F^\times$. When $F$ is non-archimedean, assume in addition that $\chi$ is the square of a character of $F^\times$. Then the following conditions are equivalent.
\begin{enumerate}[label=(\roman*)]
 \item $\Hom_{H_{n,n+1}}(\pi,\chi\boxtimes\BC)\neq0$.
 \item There exists a $2n$-dimensional $L$-parameter $\phi_0$ of $\chi$-symplectic type such that 
 $$\phi_\pi\cong\BC\oplus\phi_0.$$
\end{enumerate}
\end{thm}

\begin{rremark}
In the non-archimedean case, we also expect the theorem to hold for arbitrary characters $\chi$ of $F^\times$ as well.
Our proof method is to reduce the distinction problem to that of twisted Shalika periods, for which the criterion available to us requires $\chi$ to be a square.
\end{rremark}

\begin{rremark}
For a general character $\chi_1\boxtimes\chi_2$ of $H_{n,n+1}$, we may replace $\pi$ by $\pi\otimes\chi_2^{-1}$ and $\chi$ by $\chi_1\chi_2^{-1}$ in Theorem~\ref{Thm: main generic period existence}.
\end{rremark}

In the non-archimedean case, a similar criterion was obtained in
\cite[Theorem~3.22]{anandavardhanan2024sign}
under the additional assumption that $\abs{\Re(\chi)}\leq 1$.

To prove Theorems~\ref{Thm: main generic periods} and~\ref{Thm: main generic period existence}, we make use of the relation between generalized linear periods and twisted Shalika periods via theta correspondence.
Fix a nontrivial unitary character $\psi$ of $F$.
Recall that the Shalika subgroup of $G_{2a}$ is defined to be
\[
S_{2a} := \left\{ 
\begin{bmatrix} 
g & 0 \\ 0 & g 
\end{bmatrix} \cdot 
\begin{bmatrix} 
1_a & u \\ 0 & 1_a 
\end{bmatrix} \mid g \in G_a,\ u \in M_{a,a}(F) \right\},
\]
For a character $\chi$ of $F^\times$, denote by $\chi\boxtimes\psi$ the character of $S_{2a}$ given by
\[
(\chi\boxtimes\psi) \left( \begin{bmatrix} g & 0 \\ 0 & g \end{bmatrix} \cdot \begin{bmatrix} 1_a & u \\ 0 & 1_a \end{bmatrix}\right) := \chi(\det (g))\psi(\Tr(u)).
\]
For an irreducible representation $\tau$ of $G_{2a}$, a nonzero element of $\Hom_{S_{2a}}(\tau,\chi\boxtimes\psi)$ is called a \emph{$(\chi,\psi)$-twisted Shalika period} of $\tau$.

For an irreducible representation $\pi$ of $G_n$, denote by $\Theta_{n,m}(\pi)$ its full theta lift to $G_m$ and by $\theta_{n,m}(\pi)$ its small theta lift. We refer to Subsection~\ref{Subsec: explicit theta} for the precise definitions. 
We have the following model transition using theta correspondence.

\begin{prpt}[Proposition~\ref{Prop: model transition}]\label{Prop: main model transition}
Let $\pi$ be an irreducible representation of $G_{a+b}$ and let $\chi$ be a character of $F^\times$. Then there is an isomorphism
\[
 \Hom_{H_{a,b}}(\pi,\chi\boxtimes\BC)
 \cong\Hom_{S_{2a}}(\Theta_{a+b,2a}(\pi^\vee),\chi\boxtimes\psi).
\]
\end{prpt}
For the non-archimedean case, this has been proved in \cite[Theorem 3.1]{Gan2019Theta} and \cite[Theorem~3.2]{Lu26Shalika}.
We prove the archimedean case in Subsection~\ref{Subsec: model transition}.

In order to apply Proposition~\ref{Prop: main model transition}, we only need to consider the case when $a\leq b$. 
Suppose that $\pi$ is generic.
When $b\geq a+2$, the explicit theta correspondence implies that $\Theta_{a+b,2a}(\pi^\vee)=0$.
When $a=b$, we have $\Theta_{2a,2a}(\pi^\vee)\cong\pi$
by \cite[Theorem~1.7]{FSX2018godement}.
In the remaining case $b=a+1$, we prove the following irreducibility result.

\begin{thm}[Theorem~\ref{Thm: irreducibility}]\label{Thm: main full theta}
Let $\pi$ be an irreducible generic representation of $G_{n+1}$. If $\Theta_{n+1,n}(\pi)\neq0$, then
\[
 \Theta_{n+1,n}(\pi)\cong\theta_{n+1,n}(\pi).
\]
That is, the full theta lift is irreducible whenever it is nonzero.
\end{thm}

We briefly explain the idea of the proof of Theorem~\ref{Thm: main full theta}.
Assume that $\Theta_{n+1,n}(\pi)\neq0$ and let $\sigma:=\theta_{n+1,n}(\pi)$.
By the explicit theta correspondence, $\sigma$ is generic and $\pi^\vee\cong\BC\times\sigma$, where $\times$ denotes normalized parabolic induction.
Using the corank-one filtration of the Weil representation \cite{Minguez2008typeII,GX2026CWtheta}, we obtain a right exact sequence
\[
 \BC\times\Theta_{n,n-1}(\sigma^\vee)
 \longrightarrow\Theta_{n+1,n}(\pi)
 \longrightarrow\sigma\longrightarrow0,
\]
where the first and the third terms arise from the open and closed pieces of the filtration, respectively.

We proceed by induction on the multiplicity of the trivial representation in $\phi_\sigma$.
If this number is zero, the first term vanishes.
Otherwise, the induction hypothesis implies that the first term
is isomorphic to $\sigma$.
Since $\sigma=\theta_{n+1,n}(\pi)$ occurs with multiplicity one in the Jordan--H\"older series of $\Theta_{n+1,n}(\pi)$ \cite{GW2026TypeIIMultOne,Wu2026TypeII}, we conclude that
$\Theta_{n+1,n}(\pi)\cong\sigma$.

The paper is organized as follows.
In Section~\ref{Sec: preliminaries}, we recall the local Langlands correspondence for general linear groups and some basic facts about homology theory. In Section~\ref{Sec: theta}, we review the corank-one filtration of the Weil representation and prove Theorem~\ref{Thm: main full theta}. In Section~\ref{Sec: periods}, we prove Proposition~\ref{Prop: main model transition} and apply it to study generalized linear periods.

\subsection*{Notation and conventions}
Denote by $|\cdot|_F$ the normalized absolute value of $F$.
We write $\nu:=|\det|_F$ for the corresponding character of a general linear group. For a character $\chi$ of $F^\times$, denote by $\Re(\chi)$ the unique real number such that $|\chi|=|\cdot|_F^{\Re(\chi)}$.

The tensor products $\otimes$ and $\boxtimes$ are completed projective tensor products in the archimedean case and algebraic tensor products in the non-archimedean case.

For a locally compact group $G$, denote by $\delta_G$ its modular character.
For a Lie group $G$, we use the corresponding lowercase Gothic letter $\g$ to denote its complexified Lie algebra.

When $F$ is archimedean and $X$ is a Nash manifold, write $S(X)$ for the space of Schwartz functions on $X$.
When $F$ is non-archimedean and $X$ is a locally compact totally disconnected space, write $S(X)$ for the space of compactly supported locally constant functions on $X$.

We write $\ind$ for the unnormalized Schwartz induction in the archimedean case and the unnormalized compact induction in the non-archimedean case. We write $\Ind$ for normalized parabolic induction.

\subsection*{Acknowledgments}
I would like to thank Professor Binyong Sun for suggesting this problem to me and for his constant support and encouragement. I also thank Rui Chen for pointing out the downward model transition to me.

The major part of this work was completed during the conference \emph{Relative Langlands Program}, held at the \emph{National University of Singapore} from January 5 to 17, 2026. I am grateful to the organizers and the institute for their warm hospitality.

The author is partially supported by the New Cornerstone Science Foundation through the New Cornerstone Investigator Program awarded to Professor Xuhua He.

\subsection*{Declaration of AI use}
The main body of this paper was completed in January 2026 without the use of generative AI.
During the recent revision of the manuscript, the author used ChatGPT for polishing the exposition.
The author has verified all mathematical statements, proofs, and references and takes full responsibility for the contents of the paper.

\section{Preliminaries}\label{Sec: preliminaries}

\subsection{Local Langlands correspondence for general linear groups}\label{Subsec: LLC}
In this subsection, we recall some basic facts about the local Langlands correspondence for $G_n$.
Let $\Irr(G_n)$ be the set of equivalence classes of irreducible representations of $G_n$, and write $\pi^\vee$ for the contragredient of $\pi$.
For representations $\pi_i$ of $G_{n_i}$ with $\sum_i n_i=n$, write
\[
 \pi_1\times\cdots\times\pi_r
 :=\Ind_{P_{n_1,\ldots,n_r}}^{G_n}
 (\pi_1\boxtimes\cdots\boxtimes\pi_r)
\]
for the normalized parabolic induction, where $P_{n_1,\ldots,n_r}$ is the standard parabolic subgroup of $G_n$ with Levi subgroup $G_{n_1}\times\cdots\times G_{n_r}$.

\subsubsection{Langlands classification}
We first recall the classification of \emph{relative discrete series} of general linear groups over $F$.

Suppose first that $F$ is archimedean. For general background, we refer to \cite{Knapp1994LLC,Moeglin1997LLC} and \cite[Appendix]{Jacquet2009RankinSelberg}.
The characters of $\BC^\times$ can be uniquely written as
\[
 \chi_{k,\lambda}^{\BC}(z):=\left(\frac{z}{\sqrt{z\bar z}}\right)^k |z|_{\BC}^{\lambda},
 \qquad k\in\BZ,\quad \lambda\in\BC,
\]
and the characters of $\BR^\times$ can be uniquely written as
\[
 \chi_{k,\lambda}^{\BR}(t):=\sgn^k(t)|t|_{\BR}^{\lambda},
 \qquad k\in\{0,1\},\quad\lambda\in\BC.
\]
For $k\in\BZ_{\geq 1}$, we write $D_k$ for the discrete series of $\GL_2(\BR)$ with central character $\sgn^{k+1}$ whose minimal $\mathrm O(2)$-type has highest weight $k+1$. For $\lambda\in\BC$, put
\[
 D_{k,\lambda}:=D_k\otimes\nu^\lambda.
\]
The set of relative discrete series is given by
\[
 \begin{cases}
  \Irr(G_1), & \text{if } F=\BC;\\
  \Irr(G_1)\sqcup\{D_{k,\lambda}\mid k\in\BZ_{\geq1},\ \lambda\in\BC\},
  & \text{if } F=\BR.
 \end{cases}
\]

Suppose now that $F$ is non-archimedean. For general background, we refer to \cite{Zelevinsky1980}.
Let $\rho$ be an irreducible unitary supercuspidal representation of $G_d$ and let $x,y\in\BR$ with $x-y\in\BZ_{\geq0}$. A \emph{segment} $\Delta=[x,y]_\rho$ is a set of supercuspidal representations of the form
\[
 \rho\nu^x,\ \rho\nu^{x-1},\ \ldots,\ \rho\nu^y.
\]
The induced representation
\[
 \rho\nu^x\times\rho\nu^{x-1}\times\cdots\times\rho\nu^y
\]
has a unique irreducible subrepresentation, denoted by $\mathrm{St}(\Delta)$.
By \cite[Theorem~9.3]{Zelevinsky1980}, the representations $\mathrm{St}(\Delta)$ exhaust the relative discrete series of general linear groups over $F$.

For a relative discrete series $\delta$ of $G_a$, denote by $e(\delta)$ the unique real number such that $\delta\otimes\nu^{-e(\delta)}$ is unitary. 
Let $\delta_i$ be a relative discrete series of $G_{n_i}$ for $1\leq i\leq r$ with $\sum_i n_i=n$.
The induced representation $\delta_1\times\cdots\times\delta_r$ is called a \emph{standard module} if
\[
 e(\delta_1)\geq\cdots\geq e(\delta_r).
\]
The celebrated Langlands classification states that, for each irreducible representation $\pi$ of $G_n$, there exists a unique standard module $\delta_1 \times \cdots \times \delta_r$ (up to permutation of $i,j \in \{1,\cdots,r\}$ with $e(\delta_i)=e(\delta_j)$) such that $\pi$ is the unique irreducible quotient of $\delta_1 \times \cdots \times \delta_r$. If this is the case, we call $\pi$ the \emph{Langlands quotient} of $\delta_1 \times \cdots \times \delta_r$, and denote 
$$\pi := LQ(\delta_1\times \cdots \times \delta_r).$$
We will also use this notation for $\delta_i$ in an arbitrary order. In this case, we first arrange the $\delta_i$ in decreasing order of their exponents and then take the Langlands quotient.

We conclude by recalling the following criterion for generic representations. 

\begin{lemt}[{\cite[Theorem~6.2]{Vogan1978gelfand}, \cite[Lemma~4.8]{FSX2018godement}, \cite[Theorem~9.7]{Zelevinsky1980}}]\label{Lem: generic standard module}
Let $\pi\in\Irr(G_n)$. Then $\pi$ is generic if and only if its standard module is irreducible.
\end{lemt}

\subsubsection{Local Langlands correspondence}
Let $W_F$ be the Weil group of $F$. We write $WD_F$ for the Weil--Deligne group of $F$, with the convention that
\[
 WD_F:=
 \begin{cases}
  W_F, & \text{if } F \text{ is archimedean};\\
  W_F\times\SL_2(\BC), & \text{if } F \text{ is non-archimedean}.
 \end{cases}
\]
An \emph{$L$-parameter} for $G_n$ is an $n$-dimensional continuous semisimple representation of $WD_F$.
When $F$ is non-archimedean, we further require that its restrictions to $\SL_2(\BC)$ be algebraic.

The \emph{local Langlands correspondence} is a bijection between $\Irr(G_n)$ and the set of equivalence classes of $L$-parameters for $G_n$.
For the archimedean case, see \cite{Knapp1994LLC,Moeglin1997LLC}. For the non-archimedean case, see \cite{HT2001,Henniart2000, Scholze2013LLC}.
For $\pi\in\Irr(G_n)$, denote by $\phi_\pi$ its $L$-parameter.

We recall some basic properties of the local Langlands correspondence that will be used.
For $n=1$, the correspondence is given by local class field theory.
Accordingly, we also regard a character $\chi$ of $F^\times$ as a character of $WD_F$.
The relative discrete series of $G_n$ correspond precisely to the irreducible $L$-parameters for $G_n$.
For an irreducible representation $\pi= LQ(\delta_1\times\cdots\times\delta_r)$ of $G_n$, we have
\begin{equation*}
 \phi_\pi\cong\bigoplus_{i=1}^r\phi_{\delta_i}.
\end{equation*}
Moreover, the local Langlands correspondence is compatible with taking contragredients and twisting by characters, i.e.,
\[
 \phi_{\pi^\vee}\cong\phi_\pi^\vee,\qquad
 \phi_{\pi\otimes\chi}\cong\phi_\pi\otimes\chi.
\]

Let $\eta$ be a character of $F^\times$.
A $2n$-dimensional $L$-parameter $\phi$ is said to be \emph{of $\eta$-symplectic type} if, up to conjugacy, $\phi$ takes values in $\GSp_{2n}(\BC)$ and the following diagram commutes
\[
 \begin{tikzcd}[column sep=large, row sep=large]
  WD_F \arrow[r,"\phi"] \arrow[dr,"\eta"']
    & \GSp_{2n}(\BC) \arrow[d,"\lambda"] \\
    & \BC^\times
 \end{tikzcd},
\]
where $\lambda$ is the similitude character.
When $\eta$ is trivial, we simply say that $\phi$ is \emph{symplectic}.

\subsection{Homology theory}\label{Subsec: homology theory}
In this subsection, we recall some homology tools that will be used in our subsequent proof.
We use the same notation $\oH_i(G,V)$ for smooth homology in the
non-archimedean case and Schwartz homology in the archimedean case.

Suppose first that $F$ is non-archimedean. Let $G$ be a second countable locally profinite group. By a representation of $G$, we mean a smooth representation of $G$. For such a representation $V$, the smooth homology group $\oH_i(G,V)$ is defined as the $i$-th left derived functor of the coinvariant functor 
\[
V \longmapsto V_{G}.
\]
We refer the reader to \cite[Appendix]{Casselman1981} for more details.

Suppose now that $F$ is archimedean. Let $G$ be an almost linear Nash group. By a representation of $G$, we mean a smooth \fre representation of $G$ of moderate growth.
Denote by $\smod_G$ the category of such representations.
For $V\in\smod_G$, we write $\oH_i(G,V)$ for the $i$-th Schwartz
homology group introduced in \cite{CHEN2021108817}.
We remark that each $\oH_i(G,V)$ is naturally a locally convex topological vector
space which is not necessarily Hausdorff.

Recall that Casselman--Wallach representations are nuclear \fre spaces, NF-spaces for short.
By \cite[Lemma~A.3]{Casselman2000Bruhat}, for a fixed NF-space $V$, the functor $W\mapsto V\otimes W$ of taking the completed projective tensor product is exact on the category of NF-spaces.  

In both cases, we have
\[
 \oH_0(G,V)\cong V_G:=V\Big/\sum_{g\in G}(g-1)V,
\]
where $V_G$ is endowed with the quotient topology in the archimedean case.
Moreover, every short exact sequence
$0\to V_1\to V_2\to V_3\to0$
gives rise to a long exact sequence
\[
 \cdots\to\oH_{i+1}(G,V_3)\to\oH_i(G,V_1)
 \to\oH_i(G,V_2)\to\oH_i(G,V_3)\to\cdots.
\]
For a character $\eta$ of $G$, we have
\begin{equation*}
 \Hom_G(V,\eta)\cong\oH_0(G,V\otimes\eta^{-1})^*.
\end{equation*}
Here $*$ denotes the algebraic dual in the non-archimedean case
and the continuous dual in the archimedean case.

We next recall Shapiro's lemma and \kun formula.
Let $H$ be a closed subgroup of $G$.
When $F$ is archimedean, we further assume that $H$ is a Nash subgroup.

\begin{prpt}[Shapiro's lemma]\label{Prop: Shapiro}
Let $V$ be a representation of $H$.
For every $i\geq0$, there is a natural isomorphism
\[
 \oH_i(G,\ind_H^G V)
 \cong\oH_i(H,V\otimes\delta_G|_H\otimes\delta_H^{-1}).
\]
\end{prpt}

\begin{proof}
For the archimedean case, this is \cite[Theorem~7.5]{CHEN2021108817}.

Suppose that $F$ is non-archimedean. The case $i=0$ follows from Frobenius reciprocity \cite[Proposition~2.29]{BZ76}.
Since compact induction is exact \cite[Proposition~2.25]{BZ76} and preserves projective objects \cite[Lemma 4.3]{HS2017Annalen}, the general case follows by taking a projective resolution of $V$.
\end{proof}

\begin{prpt}[\kun formula]\label{Prop: Kunneth}
Let $G_1$ and $G_2$ be two groups as above and let $V_j$ be a
representation of $G_j$ for $j=1,2$.
When $F$ is archimedean, assume further that $V_j$ and
$\oH_i(G_j,V_j)$ are NF-spaces for all $i\geq0$ and $j=1,2$.
Then for every $i\geq0$, there is a natural isomorphism
\[
 \oH_i(G_1\times G_2,V_1\otimes V_2)
 \cong\bigoplus_{p+q=i}\oH_p(G_1,V_1)\otimes\oH_q(G_2,V_2),
\]
which is a topological isomorphism in the archimedean case.
\end{prpt}

\begin{proof}
For the archimedean case, this is \cite[Proposition~3.8]{geng2025Shalika}.
For the non-archimedean case, this follows from \cite[Lemma~3.3]{Prasad2023} with the usual algebraic argument.
\end{proof}

The following lemma is useful for calculating homology groups.

\begin{lemt}\label{Lem: homology commute ind}
Let $H$ be a reductive group and $Q$ a parabolic subgroup of $H$.
Let $V$ be a representation of $G\times Q$.
When $F$ is archimedean, assume further that $\oH_i(G,V)$ is
Hausdorff for all $i\geq0$.
Then for every $i\geq0$, there is a natural $H$-equivariant
isomorphism
\[
 \oH_i\left(G,\ind_{G\times Q}^{G\times H}V\right)
 \cong\ind_{Q}^{H}\oH_i(G,V).
\]
\end{lemt}

\begin{proof}
The archimedean case is a special case of
\cite[Lemma~3.11]{GX2026CWtheta}.
The same argument as in \cite[Lemma~3.11]{GX2026CWtheta} applies in the non-archimedean case, using \cite[Corollary~A.7]{Casselman1981} and \cite[Lemma~4.3]{HS2017Annalen}.
\end{proof}

For the rest of this subsection, we assume that $F$ is archimedean. We first recall the relation between Schwartz homology and relative Lie algebra homology.
Let $K$ be a maximal compact subgroup of $G$.

\begin{prpt}[{\cite[Theorem~7.7]{CHEN2021108817}}]
\label{Prop: homology comparison}
For every $V\in\smod_G$ and every $i\geq0$, there is a natural
topological isomorphism
\[
 \oH_i(G,V)\cong\oH_i(\g,K;V).
\]
\end{prpt}

Here and henceforth, $\oH_i(\g,K;V)$ denotes the $i$-th homology
group of the Koszul complex
\[
 \cdots\longrightarrow
 \left(\wedge^{i+1}(\g/\k)\otimes V\right)_K
 \longrightarrow\left(\wedge^i(\g/\k)\otimes V\right)_K
 \longrightarrow\left(\wedge^{i-1}(\g/\k)\otimes V\right)_K
 \longrightarrow\cdots.
\]

We have the following spectral sequence.

\begin{prpt}[Hochschild--Serre spectral sequence, {\cite[Proposition~3.8]{GX2026CWtheta}}]\label{Prop: HS}
    Let $H = L \ltimes N$ be an almost linear Nash group with $N$ being a nilpotent normal subgroup. Let $V \in \CS\mathrm{mod}_H$. If for all $j \in \BZ_{\geq 0}$, $\oH_{j}(N, V) \in \CS\mathrm{mod}_L$, then there exists a convergent first quadrant spectral sequence:
    $$
    E^2_{p,q} = \oH_{p}(L, \oH_{q}(N, V)) \implies \oH_{p+q}(H ,V).
    $$
    Furthermore,  let $G$ be a real reductive group and assume $V \in \smod_{G \times H}$,
    if for all $p,q \in \BZ_{\geq 0}$, $\oH_{p}(L, \oH_{q}(N, V))$ are Casselman--Wallach representations of $G$, then so is $\oH_{i}(H ,V)$ for all $i \in \BZ_{\geq 0}$.
\end{prpt}

The following lemma gives a sufficient condition for Schwartz homology to commute with inverse limits.

\begin{lemt}[{\cite[Lemma~3.12]{GX2026CWtheta}}]\label{Lem: homological filtration}
    Assume that $V \in \smod_{G \times H}$ admits a decreasing filtration by closed $G\times H$-stable subspaces
\[
V =: V_0 \supseteq V_1 \supseteq \cdots \supseteq V_k \supseteq \cdots
\]
such that $V \cong \varprojlim_k V / V_k$. Suppose that:
\begin{enumerate}
    \item For all $i$ and $k$, $\oH_{i}(G, V_k / V_{k+1})$ is a Casselman--Wallach representation of $H$;
    \item There exists an integer $K$ such that for all $k > K$ and all $i$, $\oH_{i}(G, V_k / V_{k+1}) = 0$.
\end{enumerate}
Then, for all $i$, we have a natural topological isomorphism
\[
\oH_{i}(G,  \varprojlim_k V / V_{k}) \;\cong\;  \varprojlim_k \, \oH_{i}(G, V / V_{k}),
\]
and the space on either side is a Casselman--Wallach representation of $H$.

\end{lemt}

We conclude this subsection by recalling the following lemma on the Schwartz homology of abelian groups.

\begin{lemt}[{\cite[Lemma 6.2.2]{aizenbud2015twisted}}]\label{Lem: regular fiber}
    Let $X$ be a Nash manifold and let $V$ be a real vector space. Let $\phi: X\to V^{\ast}$ be a Nash map. Suppose $0 \in V^{\ast}$ is a regular value of $\phi$. Let $\CT(X)$ be the space of tempered functions on $X$. Then $\phi$ induces a map 
        \[
        \chi: V \to \CT(X), \quad \chi(v)(x) = \exp(\pi \sqrt{-1} \Re (\phi(x)(v))),
        \]
    which gives an action of $V$ on $S(X)$ by $\pi(v)(f) := \chi(v) \cdot f$ (the usual multiplication). We have the following assertions.
    \begin{enumerate}[label=(\roman*)]
        \item $\oH_i(\v,S(X)) = 0$ for $i > 0$.
        
        \item Let $X_0 := \phi^{-1}(0)$, which is smooth by the regularity assumption. Denote by $r$ the restriction map $r: S(X) \to S(X_0)$. Then $r$ gives an isomorphism $\oH_0(\v,S(X)) \xrightarrow{\sim} S(X_0)$. 
        In particular, if $X_0$ is empty, then $\oH_0(\v,S(X)) = 0$.
    \end{enumerate}
\end{lemt}

\section{Type II theta lifting}\label{Sec: theta}
In this section, we study the full theta lifts of generic representations for Type~II dual pairs.

We fix the notation for this section and the next.
Let $F$ be a local field of characteristic zero. Let $\psi:F\to\mathbb{C}^{\times}$ be a nontrivial unitary character of $F$.
For positive integers $n,m$, denote by $M_{n,m}$ the space of $n\times m$ matrices with entries in $F$, and set $M_{0,m}=M_{n,0}:=\{0\}$.
Denote $\nu:=|\operatorname{det}|$, where $|\cdot|_{F}$ is the normalized absolute value of $F$. 
Let $\operatorname{Tr}: M_{n,n}\to F$ be the usual trace.
For $x \in M_{n,m}$, we write $\prescript{t}{}{x}$ for the transpose of $x$.
To distinguish the two factors in a Type~II dual pair, we set
\[
 G_n:=\GL_n(F),\qquad G'_m:=\GL_m(F),
\]
and also let $G_0=G'_0:=\{1\}$.
Let $\rho_n$ be the natural action of $G_n\times G'_n$ on $S(G_n)$
\[
 (\rho_n(g,g')f)(x):=f(g^{-1}xg'),\qquad g,x\in G_n,\quad g'\in G'_n.
\]
Denote by $\sigma_{n,m}$ the natural action of $G_n\times G'_m$ on $S(M_{n,m})$
\[
 (\sigma_{n,m}(g,g')f)(x):=f(g^{-1}xg'),\qquad g\in G_n,\quad g'\in G'_m,\quad x\in M_{n,m}.
\]
The Weil representation $\Omega_{n,m}$ of the dual pair $(G_n,G'_m)$ is given by
\[
 \Omega_{n,m}=\xi_{n,m}\otimes\sigma_{n,m},\qquad
 \xi_{n,m}(g,g'):=\nu(g)^{-\frac{m}{2}}\nu(g')^{\frac{n}{2}}.
\]

For $0\leq t\leq n$, let $P_{t,n-t}$ (or $P_t$ when no confusion arises) denote the standard parabolic subgroup of $G_n$ attached to the partition $(t,n-t)$.  
We write the Levi decomposition as $P_t=L_t\ltimes N_t$ with $L_t = G_t \times G_{n-t}$.  
Similarly, we define the standard parabolic subgroup $P'_k$ of $G'_m$ for $0\leq k\leq m$. 

\subsection{Explicit theta correspondence}\label{Subsec: explicit theta}
For $\pi\in\Irr(G_n)$, the \emph{full theta lift} of $\pi$ to $G'_m$ is defined to be
\[
\Theta_{n,m}(\pi) := (\Omega_{n,m} \otimes \pi^{\vee})_{G_n}.
\]
Note that when $F$ is archimedean, this coinvariant space is already Hausdorff \cite[Theorem~1.1]{GX2026CWtheta}.

By Howe duality \cite{Howe1989TranscendingClassicalInvTheory, Minguez2008typeII}, the full theta lift $\Theta_{n,m}(\pi)$ is of finite length and, if nonzero, admits a unique irreducible quotient, called the \emph{small theta lift} of $\pi$ and denoted by $\theta_{n,m}(\pi)$. 
Moreover, the map $\pi\mapsto\theta_{n,m}(\pi)$ is a bijection between the subsets of $\Irr(G_n)$ and $\Irr(G'_m)$ consisting of representations with nonzero full theta lifts. This bijection is known as the \emph{local theta correspondence}.

We first recall the explicit theta correspondence for Type II dual pairs. For the non-archimedean case, see \cite[Theorem~1]{Minguez2008typeII}. For the archimedean case, see \cite[Proposition~III.9]{Moeglin1989ThetaArchimedean}, \cite[Theorems~2.6, 2.9]{AB1995ExplicitThetaComplex}, and \cite[Theorem~4.5]{GW2026ThetaGL}.

\begin{thm}\label{Thm: explicit small theta}
Assume that $1\leq n\leq m$. Let $\pi=LQ(\delta_1\times\cdots\times\delta_r)\in\Irr(G_n)$, where each $\delta_i$ is a relative discrete series representation. Then $\theta_{n,m}(\pi)$ is nonzero and
\[
 \theta_{n,m}(\pi)\cong
 LQ\left(\delta_1^\vee\times\cdots\times\delta_r^\vee
 \times\nu^{\frac{m-n-1}{2}}\times\cdots\times\nu^{\frac{1-m+n}{2}}\right).
\]
\end{thm}

According to the classification of generic representations, we have the following corollaries.

\begin{cort}\label{Cor: generic downward theta}
Let $n\geq1$ and let $\pi\in\Irr(G_{n+1})$ be generic. Then $\Theta_{n+1,n}(\pi)\neq0$ if and only if
\[
 \pi^\vee\cong\BC\times\sigma
\]
for some irreducible generic representation $\sigma$ of $G_n$. In this case, $\theta_{n+1,n}(\pi)\cong\sigma$.
\end{cort}

\begin{proof}
Assume first that $\Theta_{n+1,n}(\pi)\neq0$. Let
\[
 \sigma:=\theta_{n+1,n}(\pi)=LQ(\delta_1\times\cdots\times\delta_r).
\]
According to the explicit theta correspondence, we have
\[
 \pi\cong\theta_{n,n+1}(\sigma)
 \cong LQ(\delta_1^\vee\times\cdots\times\delta_r^\vee\times\BC).
\]
Since $\pi$ is generic, Lemma~\ref{Lem: generic standard module} implies that
\[
 \pi^\vee\cong\BC\times\delta_1\times\cdots\times\delta_r
 \quad\text{and}\quad
 \sigma\cong\delta_1\times\cdots\times\delta_r.
\]
In particular, $\sigma$ is generic and $\pi^\vee\cong\BC\times\sigma$.

Conversely, if $\pi^\vee\cong\BC\times\sigma$ with $\sigma$ irreducible and generic, then $\BC\times\sigma^\vee$ is irreducible. Applying Theorem~\ref{Thm: explicit small theta} to $\sigma$ gives $\theta_{n,n+1}(\sigma)\cong\pi$. The assertion follows from Howe duality.
\end{proof}

\begin{cort}\label{Cor: generic theta vanishing}
Let $n\geq1$ and $a\geq2$. For every irreducible generic representation $\pi$ of $G_{n+a}$, we have $\Theta_{n+a,n}(\pi)=0$.
\end{cort}

\begin{proof}
Assume that $\Theta_{n+a,n}(\pi)\neq0$.
By Howe duality and Theorem~\ref{Thm: explicit small theta}, the inducing data of the standard module of $\pi$ contain the characters
\[
 \nu^{\frac{a-1}{2}},\ \nu^{\frac{a-3}{2}},\ \ldots,\ \nu^{\frac{1-a}{2}}.
\]
However, the representation
\[
 \nu^{\frac{a-1}{2}}\times\nu^{\frac{a-3}{2}}\times\cdots\times\nu^{\frac{1-a}{2}}
\]
has the trivial representation of $G_a$ as a quotient. According to Lemma~\ref{Lem: generic standard module}, this contradicts the condition that $\pi$ is generic.
\end{proof}

We will also need the following two results on full theta lifts.

\begin{prpt}[{\cite{GW2026TypeIIMultOne,Wu2026TypeII}}]\label{Prop: JH}
Let $\pi\in\Irr(G_n)$. If $\Theta_{n,m}(\pi)\neq0$, then $\theta_{n,m}(\pi)$ occurs in the Jordan--H\"older series of $\Theta_{n,m}(\pi)$ with multiplicity one.
\end{prpt}

\begin{prpt}\label{Prop: equal rank}
Let $\pi\in\Irr(G_n)$ be a generic representation. Then as representations of $G'_n$, 
\[
 \oH_i(G_n,\Omega_{n,n}\otimes\pi)\cong
 \begin{cases}
  \pi,&i=0;\\
  0,&i>0.
 \end{cases}
\]
\end{prpt}

\begin{proof}
For $i=0$, this is \cite[Theorem~1.7]{FSX2018godement}.
For $i>0$. By \cite[Proposition~1.6]{FSX2018godement}, at least one of $L(s,\pi)$ and $L(s,\pi^\vee)$ is holomorphic at $s=\frac{1}{2}$. When $F$ is archimedean, the assertion follows
from \cite[Theorem~1.3]{GW2026ThetaGL}.

When $F$ is non-archimedean, by \cite[Lemma~2.15]{HS2017Annalen}, we have
\[
 \oH_i(G_n,\Omega_{n,n}\otimes\pi)^\vee
 \cong\Ext_{G_n}^i(\Omega_{n,n},\pi^\vee)_{\mathrm{sm}},
\]
where the subscript $\mathrm{sm}$ denotes the space of $G'_n$-smooth vectors. The right hand side vanishes by \cite[Theorem~1.4]{ChenRui2025homologicaltheta}, thus the assertion follows.
\end{proof}

\subsection{Corank-one filtration}\label{Subsec: corank one}
In this subsection, we review the corank-one filtration on the Weil representation, namely a $P_1 \times G'_m$-stable filtration on the Weil representation.

We write elements of $M_{n,m}$ in column-block form as $\begin{bmatrix} a\\ b \end{bmatrix}$, where $a \in M_{1,m}, b \in M_{n-1,m}$.
For $f\in S(M_{n,m})$, we define the partial Fourier transform in the $M_{1,m}$-variable by
\[
\widehat f\left(\begin{bmatrix} a\\ b\end{bmatrix}\right)
:=\int_{M_{1,m}} f\left(\begin{bmatrix} x\\ b\end{bmatrix}\right)
\psi(\Tr(\ta x))\,dx.
\]
Conjugating the natural action \(\sigma_{n,m}\) by this partial Fourier transform yields an equivalent model $\sigma^*_{n,m}$ of the \(G_n\times G'_m\)-action on \(S(M_{n,m})\).
We record several explicit formulas for \(\sigma^*_{n,m}\),
\[
 \sigma^*_{n,m}\left(\begin{bmatrix}g_1&\\ &g_2\end{bmatrix},g'\right)
 f\left(\begin{bmatrix}a\\b\end{bmatrix}\right)
 =\nu(g_1)^m\nu(g')^{-1}
 f\left(\begin{bmatrix}\prescript{t}{}{g}_1 \cdot a \cdot \prescript{t}{}{(g')^{-1}}\\g_2^{-1} \cdot b \cdot g'\end{bmatrix}\right),
\]

\[
 \sigma^*_{n,m}\left(\begin{bmatrix}1&u\\ &1\end{bmatrix},1\right)
 f\left(\begin{bmatrix}a\\b\end{bmatrix}\right)
 =\psi(\Tr(b\ta u))f\left(\begin{bmatrix}a\\b\end{bmatrix}\right),
\]
where $g_1\in G_1$, $g_2\in G_{n-1}$, $g'\in G'_m$ and $u\in M_{1,n-1}$.

Let $M:=M_{n,m}$, $Z:=\left\{\begin{bmatrix}0\\b\end{bmatrix}\in M\ \bigg|\ b\in M_{n-1,m}\right\}$, $U:=M\setminus Z$.
Under the action $\sigma^*_{n,m}$, the space $S(M)$ contains a $P_1\times G'_m$-stable subspace $S(U)$. Set $S_Z(M):=S(M)/S(U)$. Then we have a short exact sequence
\begin{equation}\label{Eq: corank one}
 0\longrightarrow S(U)\longrightarrow S(M)\longrightarrow S_Z(M)\longrightarrow0.
\end{equation}
Note that in the non-archimedean case, we have  
\[
S_Z(M) = S(Z).
\]

\subsubsection{The non-archimedean case}
In the non-archimedean case, taking $N_1$-coinvariants is an exact functor, thus we have the following short exact sequence of $L_1\times G'_m$-representations
\[
 0\longrightarrow S(U)_{N_1}\longrightarrow
 (\sigma_{n,m})_{N_1}\longrightarrow S_Z(M)_{N_1}\longrightarrow0.
\]
The following lemma describes the $N_1$-coinvariants of the open and closed pieces.

\begin{lemt}[{\cite[Proposition~3.2]{Minguez2008typeII}}]\label{Lem: p adic filtration}
As representations of $L_1\times G'_m$, we have
\[
\begin{aligned}
 S(U)_{N_1}&\cong
 \ind_{L_1\times P'_1}^{L_1\times G'_m}
 \left(\lambda_{1,1}\otimes\rho_1\otimes\sigma_{n-1,m-1}\right),\\
 S_Z(M)_{N_1}&\cong
 \lambda_{1,0}\otimes\sigma_{n-1,m}.
\end{aligned}
\]
Here:
\begin{itemize}
    \item $G_1\times G'_1$ acts on $\rho_1$.
    \item $G_{n-1}\times G'_{m-1}$ acts on $\sigma_{n-1,m-1}$.
    \item $G_{n-1}\times G'_m$ acts on $\sigma_{n-1,m}$.
    \item $\lambda_{1,0}$ is the character defined by
                \[\lambda_{1,0} =
                    \begin{cases}
                    \nu^{m}, & \text{on } G_{1}; \\
                    \nu^{-1}, & \text{on } G'_{m}, 
                    \end{cases}\]
    and $\lambda_{1,1}$ is its restriction to $L_1\times P'_1$.
\end{itemize}
\end{lemt}

\begin{rremark}
The formulas in Lemma~\ref{Lem: p adic filtration} are slightly different from those in \cite[Proposition~3.2]{Minguez2008typeII} due to different normalization conventions.
Both the Jacquet functor and parabolic induction are normalized there, while here we use unnormalized $N_1$-coinvariants and unnormalized parabolic induction.
\end{rremark}

\subsubsection{The archimedean case}
In the archimedean case, taking $N_1$-coinvariants is no longer exact. We first study the $N_1$-homology of the open piece.

\begin{lemt}[{\cite[Lemma~5.6]{GX2026CWtheta}}]\label{Lem: arch open}
As representations of $L_1\times G'_m$, we have
\[
 \oH_i(N_1,S(U))\cong
 \begin{cases}
 \ind^{L_1\times G'_m}_{L_1\times P'_1}
 (\lambda_{1,1}\otimes\rho_1\otimes\sigma_{n-1,m-1}),&i=0;\\
 0,&i>0.
 \end{cases}
\]
Here:
    \begin{itemize}
        \item $G_1 \times G'_1$ acts on $\rho_1$;
        \item $G_{n-1} \times G'_{m-1}$ acts on $\sigma_{n-1,m-1}$;
        \item $\lambda_{1,1}$ is the character defined by
                \[\lambda_{1,1} =
                    \begin{cases}
                    \nu^{m}, & \text{on } G_{1}; \\
                    \nu^{-1}, & \text{on } P'_{1}. 
                    \end{cases}\]
    \end{itemize}
\end{lemt}

Now we turn to the closed piece. Denote $V:=M_{1,m}$ and view it as a real vector space. Then we have
\[
 S_Z(M)\cong\BC\llbracket V\rrbracket\otimes S(M_{n-1,m}).
\]
It admits a decreasing filtration by closed $P_1\times G'_m$-stable subspaces
\[
 S_Z(M)_k:=\BC\llbracket V\rrbracket_{\geq k}\otimes S(M_{n-1,m}),\qquad k\geq0,
\]
where $\BC\llbracket V\rrbracket_{\geq k}$ consists of formal power series with terms of degree at least $k$.
Let $F_k$ be the space of complex-valued homogeneous polynomials of degree $k$ on $V$.

\begin{lemt}[{\cite[Lemma~5.7]{GX2026CWtheta}}]\label{Lem: arch closed}
As a representation of $P_1\times G'_m$, we have
\[
 S_Z(M)_k/S_Z(M)_{k+1}\cong\lambda_{1,0}\otimes F_k\otimes\sigma_{n-1,m}.
\]
Here:
    \begin{itemize}
        \item $N_1$ acts trivially;
        \item $G_{n-1} \times G'_{m}$ acts on $\sigma_{n-1,m}$;
        \item $G_1\times G'_m$ acts on $F_k$ via
        \[
        ((g_1,g')\cdot P)(v)
        = P\bigl(\prescript{t}{}{g}_1\,v\,\prescript{t}{}{(g')^{-1}}\bigr),
        \]
        where $P\in F_k$ and $v\in V$;
        \item $\lambda_{1,0}$ is the character defined by
                \[\lambda_{1,0} =
                    \begin{cases}
                    \nu^{m}, & \text{on } G_{1}; \\
                    \nu^{-1}, & \text{on } G'_{m}. 
                    \end{cases}\]
    \end{itemize}
\end{lemt}

\subsection{Irreducibility of full theta lifts}\label{Subsec: irreducibility}
In this subsection, we study the full theta lifts of generic representations for the dual pair $(G_{n+1}, G'_n)$, $n\geq1$. The main result of this subsection is the following theorem.

\begin{thm}\label{Thm: irreducibility}
Let $\pi$ be an irreducible generic representation of $G_{n+1}$.
If $\Theta_{n+1,n}(\pi)\neq0$, then
\[
 \Theta_{n+1,n}(\pi)\cong\theta_{n+1,n}(\pi).
\]
That is, the full theta lift is irreducible whenever it is nonzero.
\end{thm}

We postpone the proof of Theorem~\ref{Thm: irreducibility} to the end of this subsection. 
In view of Corollary~\ref{Cor: generic downward theta}, we may assume that $\pi^\vee\cong\BC\times\sigma$, where $\sigma$ is an irreducible generic representation of $G_n$.
Using Shapiro's lemma, we have
\begin{equation}\label{Eq: theta Shapiro}
 \oH_i(G_{n+1},\Omega_{n+1,n}\otimes(\BC\times\sigma))
 \cong\oH_i\left(P_1,S(M_{n+1,n})\otimes\xi_{n+1,n} \otimes \delta_{P_1}^{-\frac{1}{2}}\otimes(\BC \boxtimes \sigma)\right).
\end{equation}
Therefore, we use the corank-one filtration in Subsection~\ref{Subsec: corank one}.
We also use the same notation as in Subsection~\ref{Subsec: corank one}.

We first calculate the homology of the open piece.

\begin{lemt}\label{Lem: open piece}
As a $G'_n$-representation, we have
\[
 \oH_i\left(P_1,S(U)\otimes\xi_{n+1,n}\otimes\delta_{P_1}^{-\frac{1}{2}}\otimes\sigma\right)
 \cong\BC\times\oH_i(G_n,\Omega_{n,n-1}\otimes\sigma), \quad \forall i \geq 0.
\]
\end{lemt}

\begin{proof}
Using the description of the open piece in the corank-one filtration, we have
\[
\begin{aligned}
    \oH_i\left(P_1,S(U)\otimes\xi_{n+1,n}\otimes\delta_{P_1}^{-\frac{1}{2}}\otimes\sigma\right)
 &\cong  \oH_i\left(L_1,\ind_{L_1\times P'_1}^{L_1\times G'_n}
 \left(\delta_{P'_1}^{\frac{1}{2}}\otimes\rho_1\otimes\Omega_{n,n-1}\otimes\sigma\right)\right) \\
 &\cong  \ind_{P'_1}^{G'_n}\left(\delta_{P'_1}^{\frac{1}{2}}\otimes
   \left(\BC\boxtimes\oH_i(G_n,\Omega_{n,n-1}\otimes\sigma)\right)\right).
\end{aligned}
\]
Here the first isomorphism follows from Lemmas~\ref{Lem: p adic filtration} and~\ref{Lem: arch open}, and the second follows from Lemma~\ref{Lem: homology commute ind} and \kun formula with the following fact
\[
 \oH_p(G_1,\rho_1)\cong
 \begin{cases}
 \BC,&p=0,\\
 0,&p>0.
 \end{cases}
\]
\end{proof}

Now we turn to the closed piece.

\begin{lemt}\label{Lem: closed piece}
As $G'_n$-representations, we have
\[
 \oH_i\left(P_1,S_Z(M)\otimes\xi_{n+1,n}
 \otimes\delta_{P_1}^{-\frac{1}{2}}\otimes\sigma\right)
 \cong
 \begin{cases}
  \sigma,&i=0,1,\\
  0,&i>1.
 \end{cases}
\]
\end{lemt}

\begin{proof}
We claim that restriction to $Z$ induces an isomorphism
\begin{equation}\label{Eq: closed reduction}
 \oH_i\left(P_1,S_Z(M)\otimes\xi_{n+1,n}\otimes \delta_{P_1}^{-\frac{1}{2}}\otimes\sigma\right)
 \cong\nu^{-\frac{1}{2}}\otimes
 \oH_i\left(L_1,\Omega_{n,n}\otimes(\sigma\otimes\nu^{\frac{1}{2}})\right), \quad \forall i \geq 0.
\end{equation}
When $F$ is non-archimedean, this follows from Lemma~\ref{Lem: p adic filtration}.

Now assume that $F$ is archimedean. We first calculate the associated $P_1$-homology of the graded pieces in the corank-one filtration.
According to Lemma~\ref{Lem: arch closed} and the Hochschild--Serre spectral sequence, we reduce to studying
\begin{equation}\label{Eq: closed graded piece homology}
 \nu^{-\frac{1}{2}}\otimes
 \oH_i\left(L_1,\wedge^j\n_1\otimes F_k
 \otimes\Omega_{n,n}\otimes
 (\sigma\otimes\nu^{\frac{1}{2}})\right),
 \qquad i,j,k\geq0.
\end{equation}
For $t\in\BR_{>0}\subset G_1$, the action of $t$ on $\bigwedge^j\n_1$ is by $t^j$ and its action on $F_k$ is by $t^k$. Consequently, $\BR_{>0}$ acts on the coefficient in \eqref{Eq: closed graded piece homology} by the scalar character $t\mapsto t^{j+k}$.
Since $\BR_{>0}$ is contained in the center of $L_1$, the homology groups in \eqref{Eq: closed graded piece homology} vanish unless $j=k=0$. When $j=k=0$, \eqref{Eq: closed graded piece homology} is just the right hand side of \eqref{Eq: closed reduction}.
Now \eqref{Eq: closed reduction} follows directly from the associated long exact sequence and Lemma~\ref{Lem: homological filtration}.

Now we calculate the right hand side of \eqref{Eq: closed reduction}. Using Proposition~\ref{Prop: equal rank}, we have 
\[
 \nu^{-\frac{1}{2}}\otimes
 \oH_i\left(L_1,\Omega_{n,n}
 \otimes(\sigma\otimes\nu^{\frac{1}{2}})\right)
 \cong\nu^{-\frac{1}{2}}\otimes\oH_i(G_1,\BC)
 \otimes(\sigma\otimes\nu^{\frac{1}{2}})
 \cong\oH_i(G_1,\BC)\otimes\sigma.
\]
Thus the lemma follows from the fact that
\[
 \oH_i(G_1,\BC)\cong
 \begin{cases}
  \BC,&i=0,1;\\
  0,&i\geq 2.
 \end{cases}
\]
\end{proof}

Now we are ready to prove the main theorem of this subsection.

\begin{proof}[Proof of Theorem~\ref{Thm: irreducibility}]
Assume that $\Theta_{n+1,n}(\pi)\neq0$ and denote $\sigma:=\theta_{n+1,n}(\pi)$. By Corollary~\ref{Cor: generic downward theta}, $\sigma$ is generic and $\pi^\vee\cong\BC\times\sigma$.
Combining the Lemmas~\ref{Lem: open piece} and~\ref{Lem: closed piece}, we obtain the following right exact sequence.
\begin{equation*}\tag{ES1}\label{Eq: ES1}
\sigma \xrightarrow{\partial} \BC\times\Theta_{n,n-1}(\sigma^\vee) \xrightarrow{} \oH_0(G_{n+1},\Omega_{n+1,n}\otimes(\BC\times\sigma)) \xrightarrow{}\sigma \xrightarrow{}0,
\end{equation*}
where $\partial$ is the connecting homomorphism.

By Lemma~\ref{Lem: generic standard module}, we have
\[
 \sigma\cong\delta_1\times\cdots\times\delta_r,
\]
where the $\delta_i$ are relative discrete series.
We prove the theorem by induction on
\[
 k:=\#\{1\leq i\leq r \mid \delta_i\cong\BC\}.
\]

Suppose first that $k=0$. If $n\geq2$, then $\Theta_{n,n-1}(\sigma^\vee)=0$ by Corollary~\ref{Cor: generic downward theta}. If $n=1$, then $\sigma$ is a nontrivial character and $\Theta_{1,0}(\sigma^\vee)=\oH_0(G_1,\sigma)=0$. According to \eqref{Eq: ES1}, we have $\Theta_{n+1,n}(\pi)\cong\sigma$.

Now assume that $k\geq1$ and that the assertion holds for $k-1$. We claim that
\[
 \BC\times\Theta_{n,n-1}(\sigma^\vee)\cong\sigma.
\]
For $n=1$, we have $\sigma=\BC$ and the claim follows from $\Theta_{1,0}(\BC)\cong\BC$.
Now suppose that $n\geq2$, we can permute the inducing representations such that
\[
 \sigma\cong\BC\times\sigma',
\]
where $\sigma'$ is an irreducible generic representation of $G_{n-1}$. By Corollary~\ref{Cor: generic downward theta} and the induction hypothesis, we have
\[
 \Theta_{n,n-1}(\sigma^\vee)\cong\theta_{n,n-1}(\sigma^\vee)\cong\sigma'.
\]
This proves the claim.
Using this isomorphism, we rewrite \eqref{Eq: ES1} as
\begin{equation*}\tag{ES2}\label{Eq: ES2}
 \sigma\xrightarrow{\partial}\sigma
 \xrightarrow{f_1}\Theta_{n+1,n}(\pi)
 \xrightarrow{f_2}\sigma\xrightarrow{}0,
\end{equation*}
By Proposition~\ref{Prop: JH}, $\sigma$ occurs once in the Jordan--H\"older series of $\Theta_{n+1,n}(\pi)$. Therefore, the map $f_1$ in \eqref{Eq: ES2} is zero, and the map $f_2$ is an isomorphism.
\end{proof}

\begin{rremark}
    In fact, we can explicitly compute the connecting morphism $\partial$ in \eqref{Eq: ES2} and see that it is closely related to the persistence map for Type~II dual pairs. Using this observation, one can show that $\partial$ is surjective, and hence obtain a proof of Theorem~\ref{Thm: irreducibility} independent of the multiplicity one property in Proposition~\ref{Prop: JH}. We leave the details to the interested reader.
\end{rremark}

\section{Generalized linear periods}\label{Sec: periods}
In this section, we study the existence and uniqueness of generalized linear periods for generic representations. Using theta lifting, we reduce the questions to the corresponding ones for twisted Shalika periods.

\subsection{Model transition}\label{Subsec: model transition}
In this subsection, we study the following model transition between generalized linear periods and Shalika periods.

\begin{prpt}\label{Prop: model transition}
Let $\pi$ be an irreducible representation of $G_{a+b}$
and let $\chi$ be a character of $F^\times$.
Then there is an isomorphism
\[
 \Hom_{H_{a,b}}(\pi,\chi\boxtimes\BC)
 \cong\Hom_{S_{2a}}(\Theta_{a+b,2a}(\pi^\vee),\chi\boxtimes\psi).
\]
\end{prpt}

When $F$ is non-archimedean, this proposition was proved
by Gan \cite[Theorem~3.1]{Gan2019Theta} for $a=b$ and by Lu
\cite[Theorem~3.2]{Lu26Shalika} for $a\neq b$.

For the rest of this subsection, we assume that $F$ is archimedean. We follow the proof of \cite[Theorem~7.5]{geng2025Shalika}, where the case $a=b$ was treated.

Consider the dual pair $(G_{a+b},G'_{2a})$. We identify $G'_a$ with its image in $G'_{2a}$ under the diagonal embedding $g'\mapsto\diag(g',g')$. Then the Shalika subgroup of $G'_{2a}$ is equal to
\[
 S_{2a}=G'_a\ltimes N,\qquad
 N:=\left\{n(u):=\begin{bmatrix}1_a&u\\ &1_a\end{bmatrix}\ \bigg|\ u\in M_{a,a}\right\}.
\]
Recall that we have fixed a nontrivial unitary character $\psi$ of $F$.
We also use $\psi$ to denote the character $n(u)\mapsto\psi(\Tr u)$ of $N$.

We first calculate the twisted $N$-homology of $\Omega_{a+b,2a}$.

\begin{lemt}\label{Lem: twisted homology}
As representations of $G_{a+b}\times G'_a$, we have
\[
 \oH_i(N,\Omega_{a+b,2a}\otimes\psi^{-1})\cong
 \begin{cases}
 \ind_{H_{a,b}}^{G_{a+b}\times G'_a}\BC,&i=0;\\
 0,&i>0.
 \end{cases}
\]
Here $H_{a,b}$ is embedded in $G_{a+b}\times G'_a$ via
\[
 \diag(g_1,g_2)\longmapsto(\diag(g_1,g_2),g_1).
\]
\end{lemt}

\begin{proof}
For $f\in S(M_{a+b,2a})$, we take the partial Fourier
transform in the last $a$ columns given by
\[
 \widehat f(x,y):=\int_{M_{a+b,a}}
 f\begin{pmatrix}x&z\end{pmatrix}
 \psi(-\Tr(\prescript{t}{}{y}z))\,dz,
 \qquad x,y\in M_{a+b,a}.
\]
In this realization, the action of $n(u)$ on
$\Omega_{a+b,2a}\otimes\psi^{-1}$ is given by
\[
 (n(u)\cdot f)(x,y)
 =\psi\left(\Tr\left((\prescript{t}{}{y}x-1_a)u\right)\right)f(x,y), \quad u\in M_{a,a},\ x,y\in M_{a+b,a}.
\]
Consider the map
\[
\begin{array}{rccl}
 \varphi: & M_{a+b,a}\times M_{a+b,a} & \longrightarrow & M_{a,a}\\
          & (x,y) & \longmapsto & \prescript{t}{}{y}x-1_a.
\end{array}
\]
Let $\CO:=\varphi^{-1}(0)$. For $(x,y)\in\CO$, we have
\[
 d\varphi_{(x,y)}(A,B)
 =\prescript{t}{}{y}A+\prescript{t}{}{B}x.
\]
Consider $C\in M_{a,a}$, we have $d\varphi_{(x,y)}(xC,0)=C$, thus $0$ is a regular value of $\varphi$.
Using Lemma~\ref{Lem: regular fiber}, we obtain
\[
 \oH_i(N,\Omega_{a+b,2a}\otimes\psi^{-1})\cong
 \begin{cases}
  S(\CO),&i=0;\\
 0,&i>0.
 \end{cases}
\]

The action of $G_{a+b}\times G'_a$ on $S(\CO)$ is given by
\[
 ((g,g')\cdot f)(x,y)
 =f(g^{-1}xg',\prescript{t}{}{g}y
 \prescript{t}{}{(g')^{-1}}),\quad g\in G_{a+b},\ g'\in G'_a.
\]
Note that the corresponding action on $\CO$ is transitive. Let
\[
 x_0=y_0:=\begin{bmatrix}1_a\\0\end{bmatrix},
\]
the stabilizer at $(x_0,y_0)$ is precisely $H_{a,b}$ under the above embedding. Thus we get
\[
 S(\CO)\cong S(H_{a,b}\backslash(G_{a+b}\times G'_a))
 \cong\ind_{H_{a,b}}^{G_{a+b}\times G'_a}\BC.
 \qedhere
\]
\end{proof}

\begin{proof}[Proof of Proposition~\ref{Prop: model transition}]
We have the following isomorphisms
\[
\begin{aligned}
 &\oH_0\left(S_{2a},\Theta_{a+b,2a}(\pi^\vee)\otimes(\chi^{-1}\boxtimes\psi^{-1})\right)\\
 \cong&\oH_0\left(G_{a+b}\times G'_a,
   \oH_0(N,\Omega_{a+b,2a}\otimes\psi^{-1})\otimes(\pi\boxtimes\chi^{-1})\right)\\
 \cong&\oH_0\left(G_{a+b}\times G'_a,
   \left(\ind_{H_{a,b}}^{G_{a+b}\times G'_a}\BC\right)\otimes(\pi\boxtimes\chi^{-1})\right)\\
   \cong&\oH_0(H_{a,b},\pi\otimes(\chi^{-1}\boxtimes\BC))
\end{aligned}
\]
Here, the first isomorphism is obtained by commuting the order of taking coinvariants, the second follows from Lemma~\ref{Lem: twisted homology}, and the last follows from Shapiro's lemma.
The proposition now follows by taking duals.
\end{proof}

\subsection{Generalized linear periods of generic representations}\label{Subsec: main theorem proof}
In this subsection, we study the existence and uniqueness of generalized linear periods for generic representations. We begin with the following multiplicity one and vanishing results.

\begin{thm}\label{Thm: uniqueness}
Let $\pi$ be an irreducible generic representation of $G_{a+b}$ and let $\chi$ be a character of $H_{a,b}$. Then
\[
 \dim\Hom_{H_{a,b}}(\pi,\chi)\leq1.
\]
Moreover, if $|a-b|\geq2$, then
\[
 \Hom_{H_{a,b}}(\pi,\chi)=0.
\]
\end{thm}

\begin{proof}
By interchanging the two blocks if necessary, we may assume that $a\leq b$.
Write the given character of $H_{a,b}$ as $\chi_1\boxtimes\chi_2$. Since
\[
 \Hom_{H_{a,b}}(\pi,\chi_1\boxtimes\chi_2)
 \cong\Hom_{H_{a,b}}(\pi\otimes\chi_2^{-1},\chi_1\chi_2^{-1}\boxtimes\BC),
\]
it suffices to consider characters of the form $\chi\boxtimes\BC$.
By Proposition~\ref{Prop: model transition}, we have
\[
 \Hom_{H_{a,b}}(\pi,\chi\boxtimes\BC)
 \cong\Hom_{S_{2a}}(\Theta_{a+b,2a}(\pi^\vee),\chi\boxtimes\psi).
\]
If $b\geq a+2$, then $\Theta_{a+b,2a}(\pi^\vee)=0$ by Corollary~\ref{Cor: generic theta vanishing}.
If $b=a$ or $b=a+1$, then $\Theta_{a+b,2a}(\pi^\vee)$ is either zero or irreducible by Proposition~\ref{Prop: equal rank} and Theorem~\ref{Thm: irreducibility}, respectively. The assertion follows from the uniqueness of twisted Shalika periods \cite[Theorem~A]{chen2020uniqueness}.
\end{proof}

Then we study the existence of generalized linear periods when $b=a+1$.

\begin{thm}\label{Thm: existence}
Let $\pi$ be an irreducible generic representation of $G_{2n+1}$ and let $\chi$ be a character of $F^\times$. When $F$ is non-archimedean, assume in addition that $\chi$ is the square of a character of $F^\times$. Then the following conditions are equivalent.
\begin{enumerate}[label=(\roman*)]
 \item $\Hom_{H_{n,n+1}}(\pi,\chi\boxtimes\BC)\neq0$.
 \item There exists a $2n$-dimensional $L$-parameter $\phi_0$ of $\chi$-symplectic type such that 
 $$\phi_\pi\cong\BC\oplus\phi_0.$$
\end{enumerate}
\end{thm}

\begin{proof}
For every $\tau\in\Irr(G_{2n})$, using the explicit theta correspondence, we have
\[
 \phi_{\theta_{2n,2n+1}(\tau)}
 \cong\BC\oplus\phi_\tau^\vee.
\]
It follows from Howe duality and the local Langlands correspondence
that
\[
 \theta_{2n+1,2n}(\pi^\vee)\cong\tau
 \quad\Longleftrightarrow\quad
 \phi_\pi\cong\BC\oplus\phi_\tau.
\]
In this case, since $\pi$ is generic, by Corollary~\ref{Cor: generic downward theta} and Theorem~\ref{Thm: irreducibility}, $\tau$ is generic and
\[
 \Theta_{2n+1,2n}(\pi^\vee)\cong\tau.
\]

By Proposition~\ref{Prop: model transition}, we have
\[
 \Hom_{H_{n,n+1}}(\pi,\chi\boxtimes\BC)
 \cong\Hom_{S_{2n}}(\Theta_{2n+1,2n}(\pi^\vee),
 \chi\boxtimes\psi).
\]
Thus, it suffices to show that for every irreducible generic
representation $\tau$ of $G_{2n}$,
\[
 \Hom_{S_{2n}}(\tau,\chi\boxtimes\psi)\neq0
 \quad\text{if and only if}\quad
 \phi_\tau \text{ is of $\chi$-symplectic type}.
\]
When $F$ is archimedean, this is precisely
\cite[Theorem~1.3]{geng2025Shalika}.

Suppose now that $F$ is non-archimedean.
Write $\chi=\mu^2$ for some character $\mu$ of $F^\times$.
Since $\det(\diag(g,g))=(\det g)^2$, we have
\[
 \Hom_{S_{2n}}(\tau,\chi\boxtimes\psi)
 \cong\Hom_{S_{2n}}(\tau\otimes\mu^{-1},\BC\boxtimes\psi).
\]
By \cite[Corollary~1.1]{matringe2017shalika} and
\cite[Corollary~3.15]{Matringe2015BF},
the latter space is nonzero if and only if
$\phi_{\tau\otimes\mu^{-1}}$ is symplectic, which is equivalent to $\phi_\tau$ being of $\chi$-symplectic type.
\end{proof}

\printbibliography

\end{document}